\documentclass{article}

\usepackage[a4paper, total={6in, 9in}]{geometry}
\usepackage{amsmath}
\usepackage{amssymb}
\usepackage{amsthm}
\usepackage{stackengine}
\usepackage{parskip}
\usepackage{changepage}
\usepackage{tikz}
\usepackage{soul}
\usepackage{bm}
\usepackage{makecell}
\usepackage{url}
\usepackage{hhline}
\usepackage{hyperref}
\hypersetup{hidelinks}
\usepackage[font=bf]{caption}

\newcommand\norm[1]{\left\Vert#1\right\Vert}
\newcommand\abs[1]{\left|#1\right|}
\newcommand\set[1]{\left\{#1\right\}}
\newcommand\iprod[1]{\left\langle#1\right\rangle}
\newcommand\paren[1]{\left(#1\right)}

\usepackage[capitalise,nameinlink]{cleveref}
\numberwithin{equation}{section}
\newtheorem{theorem}{Theorem}[section]
\newtheorem{lemma}[theorem]{Lemma}
\newtheorem{proposition}[theorem]{Proposition}
\newtheorem{corollary}[theorem]{Corollary}

\title{A Sufficient Condition for Minimizing the Energy of Configurations on $S^1$ with an Application to the $p$-Frame Potentials}
\author{Daniel Riley}
\date{\today}

\begin{document}
\maketitle

\begin{abstract}
Consider the problem of minimizing the potential energy of a finite configuration of points constrained to the unit circle $S^1\subset\mathbb{R}^2$ across all configurations of the same cardinality $N$. For a broad class of functions, we develop a sufficient condition for $N$ regularly spaced points to be the unique energy-minimizing configuration. We show the $p$-frame potentials satisfy this criterion for a wide range of $p$, increasing the range for which the configuration is known to be minimizing. In addition, for the $p$-frame potentials with even parameter $p$ we fully settle the problem of characterizing when the minimizing configurations are unique and when there exist (uncountably many) distinct minimizing configurations.
\end{abstract}

\section{Introduction}
\subsection{Background for Generic Potentials}
Given a collection of $N$ many unit-norm vectors $X=\{x_k\}_{k=1}^N\subset\mathbb{R}^d$ and a function $f\in C[-1,1]$, define the \textit{$f$-energy of} $X$ as
$$E_f(X):=\sum_{x,y\in X}f\paren{\iprod{x,y}}.$$

We are interested in the problem of minimizing the $f$-energy across all $N$ point configurations on the sphere $S^{d-1}$, permitting duplicate points. Thus when we speak of a minimizing configuration, we mean it to be minimal across configurations of the same cardinality. As $f$ is continuous, compactness of the sphere guarantees the existence of a solution. When we consider the \textit{uniqueness} of a minimizing configuration, because the $f$-energy is invariant under orthogonal transformations, the uniqueness of such a configuration is understood as unique up to such transformations.

On the sphere, a function $f(t)$ of inner products can be expressed as a function $g(d):=f(1-d^2/2)$ of distances, as $|x-y|^2=2-2\iprod{x,y}$ for points on $S^{d-1}$. Similarly, given a function of distances $g(d)$, we have a function of inner products given by $f(t):=g(\sqrt{2-2t})$. Temporarily allowing a slightly broader class of potentials than $C[-1,1]$, the problem of minimizing $E_f$ includes the Thomson problem where $g(d)=1/d$, itself a special case of the more general problem of minimizing the Riesz potentials with $g(d)=d^{-s}$ for a real parameter $s>0$; see \cite{saffDiscreteEnergy} for an overview of such problems.

It is often useful to rewrite the potential $f$ in terms of a polynomial basis. The \textit{Gegenbauer polynomials} are a sequence of polynomials forming an orthogonal basis for the weighted space $L^2([-1,1],(1-t^2)^{(d-3)/2}\,dt)$. These generalize the \textit{Chebyshev polynomials} which are equivalent to the Gegenbauer polynomials with $d=2$, and they are specific instances of the more general Jacobi polynomials. Gegenbauer polynomials are related to the \textit{spherical harmonics} on $S^{d-1},$ which form an orthonormal sequence of polynomials in $\mathbb{R}^d$ with respect to the surface measure on the sphere. For each $n\geq0$, the space $V_n$ of spherical harmonics of degree $n$ is defined to be the $n$-th eigenspace of the Laplacian; see \cite{levenshtein} for details. Following the exposition in \cite{bilyk}, choosing an orthonormal basis $\set{Y_{n,k}}_{k=1}^{\dim V_n}$ for each $V_n$, the well-known \textit{addition formula} for spherical harmonics on $S^{d-1}$ relates the Gegenbauer polynomial $C_n(t)$ to the spherical harmonics via the equality
\begin{equation*}
    C_n(\iprod{x,y})=\frac{1}{\dim V_n}\sum_{k=1}^{\dim{V_n}}Y_{n,k}(x)\overline{Y_{n,k}(y)}\qquad\text{for all $x,y\in S^{d-1}$}.
\end{equation*}
It follows that if $f(t)=\sum_{n\geq0}\widehat{f}_nC_n(t)$, then, supposing absolute convergence of the series $\sum_{n\geq0}\widehat{f}_n$, appealing to Fubini's theorem
\begin{align}
    E_f(X)&=\sum_{x\in X}\sum_{y\in X}\sum_{n\geq0}\widehat{f}_nC_n(\iprod{x,y})\notag\\
    &=\sum_{n\geq0}\frac{1}{\dim V_n}\sum_{k=1}^{\dim{V_n}}\widehat{f}_n\sum_{x\in X}\sum_{y\in X}Y_{n,k}(x)\overline{Y_{n,k}(y)}\notag\\
    &=\sum_{n\geq0}\frac{1}{\dim V_n}\sum_{k=1}^{\dim{V_n}}\widehat{f}_n\abs{\sum_{x\in X}Y_{n,k}(x)}^2.\label{gegenbauer decomposition}
\end{align}
These ideas are carried out in greater detail in \cite{daiXu}. The constant $\widehat{f}_0$ does not affect the minimizing configurations of $E_f$ as $V_0=\mathbb{C}$ regardless of the dimension $d$, so that $\abs{\sum_{x\in X}Y_{0,0}(x)}^2=N^2$ regardless of $X$. Thus for the sake of minimizing $E_f$, we need only worry about the coefficients $\widehat{f}_n$ when $n\geq1$. If $\widehat{f}_n\geq0$ for all $n\geq1$, then we say $f$ is a \textit{positive-definite} kernel. If, further, $\widehat{f}_n=0$ for $n>t$ where $t\in\mathbb{N}$, then we see that $f$ is a polynomial of degree at most $t$. For such $f$, it follows from \eqref{gegenbauer decomposition} that any $X$ such that $\sum_{x\in X}Y_{n,k}(x)=0$ for all $n\in\set{1,\ldots,t}$ and all $k\in\set{1,\ldots,\dim V_n}$ is a minimizer of $E_f.$ As the system of polynomials $\set{Y_{n,k}}$ forms an orthonormal basis, each $Y_{n,k}$ for $n\geq1$ integrates to $0$ over the sphere. Thus asking $X$ to satisfy $\sum_{x\in X}Y_{n,k}(x)=0$ is equivalent to asking that $X$ exactly integrate polynomials on the sphere of degree up to $t$. This motivates the definition of a spherical $t$-design. A \textit{spherical $t$-design} is a configuration $X$ such that
\begin{equation}\label{t-design}
    \frac{1}{N}\sum_{x\in X}q(x)=\int_{S^{d-1}}q(t)\,d\sigma(t)\qquad\text{for all polynomials $q$ of degree at most $t$,}
\end{equation}
where $\sigma$ is the normalized surface measure on $S^{d-1}$.

Minimizing \eqref{gegenbauer decomposition} is nontrivial when $f$ is not a positive-definite polynomial. The most widely employed technique involves constructing an auxiliary positive-definite polynomial which approximates $f$; such techniques are referred to as \textit{linear programming}. The authors in \cite{cohnKumar} use linear programming bounds to show that for any potential $f\in C^\infty[-1,1]$ with $f^{(k)}\geq0$ for all $k\geq0$, the minima are attained when $X$ is a \textit{sharp configuration}; loosely speaking, these are configurations that are $t$-designs of maximum strength $t$ (across configurations with the same number of points) that also have a relatively small number of distinct pairwise inner products. For such potentials, they construct a positive-definite polynomial $h$ satisfying $h(t)\leq f(t)$ and $h(\iprod{x,y})=f(\iprod{x,y})$ for all $x,y\in X$. As $h$ is a positive-definite polynomial, $E_h$ is minimized if $X$ is a $t$-design of sufficient strength, and as $E_h(Y)\leq E_f(Y)$ for all $Y$, the configuration $X$ is also the minimum of the $f$-energy. Sharp configurations are those with exactly the required strength $t$ of $t$-design necessary to ensure the procedure works.

\subsection{Background for $p$-Frame Potentials}
A particular potential of interest is the \textit{$p$-frame potential}, where $f(t)=\abs{t}^p$ for a real parameter $p>0$. Over the years, many different proofs of minima for many different combinations of parameters $N$, $d$, and $p$ have been given; so many that organizing and categorizing all known results is a substantial undertaking, which we report here. Note now that when we speak of the uniqueness of a minimizing configuration, in addition to uniqueness up to orthogonal transformations we also need to account for replacing any individual $x\in X$ with $-x$ as $\abs{\iprod{x,y}}^p=\abs{\iprod{-x,y}}^p.$

The case of $p=2$ was studied by Benedetto and Fickus in \cite{benedetto_fickus} under the name ``frame potential,'' where they showed that the minimizing configurations for $N\geq d$ are exactly the \textit{tight frames} with $N$ elements, that is, the configurations $X$ such that
\begin{equation}\label{FUNFT}
\frac{1}{N}\sum_{x\in X}xx^T=\frac{1}{d}I_{d\times d}.
\end{equation}
They additionally demonstrate that such configurations always exist. If we loosen the definition \eqref{t-design} to account only for monomials $q$ of even degrees up to $2t$, then we call such a configuration a \textit{projective $t$-design}, as linear combinations of such functions are well-defined on $\mathbb{RP}^{d-1}$. The condition in \eqref{FUNFT} is equivalent to $X$ being a projective $1$-design, see for example \cite{waldron}. Generalizing this fact for even $p\geq2$, the authors in \cite{pf_d2} show that if there exists an $N$ point projective $p/2$-design $X$ (equivalently, $X\cup (-X)$ is a spherical $p$-design), it minimizes $E_f$. One can see this from the fact that $\abs{t}^{p}$ is a positive-definite polynomial of degree $p$ for even $p$, see for example \cite{bilyk}; we later carry out this computation explicitly for $d=2$ in \cref{chebyshev coefficients} and provide exact conditions on when existence and uniqueness holds for in \cref{Main Theorem B}.

For $p\not\in2\mathbb{N}$, less is known about the minimizing configurations of the $p$-frame potentials. A result from \cite{EhlerOkoudjou} show that for $0<p<2$, whenever $N=kd$ the configuration of $k$ copies of an orthonormal basis is the unique minimizer of $E_f$. Thus in $d=2$ only when $N$ is odd do we still need to consider what happens for $p<2$; the authors of \cite{benavOkoudjou} show that $\lfloor\frac{N}{2}\rfloor$ copies of an orthonormal basis plus one additional vector from the same basis is the unique minimum for $0<p<\frac{\ln3}{\ln 2}$. For other dimensions $d>2$, a result from \cite{glazyrinPark} shows that when $N=d+m$ with $m<d$ and $1\leq p\leq 1+\epsilon_{m}$ with $\epsilon_m<1$ depending on $m$, subsets of size $N$ from a duplicated orthonormal basis are the unique minima.

The authors in \cite{bilyk} extend linear programming techniques set forth in \cite{cohnKumar} to functions evaluated at the geodesic distance between points in the projective spaces $\mathbb{RP}^{d-1}$ provided the potential $f:[-1,1]\to\mathbb{R}$ is such that $f^{(k)}\geq0$ for all $0\leq k\leq M$ and $f^{(M+1)}\leq0$. They demonstrate that a class of configurations called \textit{tight projective $M$-designs} are minima for such $f$; these are configurations in the projective spaces which are analogous to tight $M$-designs on the sphere. Fewer examples are known of the former than the latter. A particular consequence of their proof technique --- probability measures played the role of finite configurations on the sphere --- is that when an $n$ point tight projective $M$-design exists, then the configuration of $k$ copies of the design is a minimizer of the potential $f$ for any $N=kn$ where $k\in\mathbb{N}$. Because $f(t)=\abs{t}^p$ is an even function and therefore may be thought of as a function of geodesic distances on $\mathbb{RP}^{d-1}$, the derivative condition is met for $2M-2\leq p\leq2M$ when thought of as such a function; the details are carried out in \cite{bilyk} (we replicate their argument for $d=2$ in \cref{RP1 to S1}). This generalizes the $N=kd$ case in \cite{EhlerOkoudjou} as orthonormal bases are projective $1$-designs. They additionally show that this exactly characterizes the minima when $2M-2<p<2M$, but do not preclude the existence of perhaps many distinct configurations that satisfy the criteria. In $d=2$, tight projective $M$-designs exist for all $M$; the \textit{projective $N$-gon}
\vspace{1mm}
$$X_N^{(h)}:=\set{\paren{\cos\paren{\frac{\pi j}{N}},\sin\paren{\frac{\pi j}{N}}}:j\in\set{0,1,\ldots,N-1}}$$

\vspace{-1mm}
is an example of a tight projective $(N-1)$-design.

The authors of \cite{pf_d2} also use linear programming techniques to show for that when $p>4\lfloor\frac{N}{2}\rfloor-2$ in dimension $d=2$, the configuration $X_N^{(h)}$ is the unique minimizer, and is a perhaps not unique minimizer when $p\leq 4\lfloor\frac{N}{2}\rfloor-2$ is even. They show further for the special case of $N=4$ that $X_4^{(h)}$ is the unique minimizer for $p>2$, completely solving the case $N=4$ for all $p$. Combining this with the aforementioned result from \cite{bilyk} for $d=2$, the minima are uniquely determined for all $p>2N-4$ except for $p=2N-2$ when $N$ is even, where it is only known that the configuration is one of possibly many minima.

Whenever $N=d+1$, the range $0<p<2$ is completely solved by the authors in \cite{xuxu}. Define $L^d_k$ to be the \textit{lifted simplex}, the configuration consisting of the simplex of $k+1$ vectors in $\mathbb{R}^k$ embedded in $\mathbb{R}^d$ together with $d-(k+1)$ many vectors forming an orthonormal basis for $(\mathbb{R}^k)^\perp\subset\mathbb{R}^d.$ For a certain sequence of $0=p_0<\ldots<p_{d}=2,$ the lifted simplex $L^d_k$ is the unique minimizer of $E_f$ for all $p\in[p_{k-1},p_k]$ except when $p\in\set{p_1,\ldots,p_{d-1}}$ where only $L^d_k$ and $L^d_{k-1}$ are minima.

Finally, when an \textit{equiangular tight frame} exists, it is a minimum for all $p\geq2$ as proven in \cite{EhlerOkoudjou}. Such a configuration $X$ satisfies \eqref{FUNFT} in addition to $\abs{\iprod{x,y}}=c$ for all $x,y\in X$ where $c$ is some constant. In $\mathbb{R}^d$, this may only occur when $N\leq \frac{d(d+1)}{2},$ but this is not a sufficient condition. Moreover, there may exist multiple equiangular tight frames of a given combination of parameters $N$ and $d$ that are not similar via an orthogonal transformation.

A summary of this section can be found in \cref{p minima table}, showing the combination of parameters $p$, $N$, and $d$ for which there exists a proof of a minimizing configuration, noting when such configurations are proven to be unique. What remains to be shown in $d=2$ are therefore the minima for $N\geq 5$, for parameters $p\in(2k-4,2k-2)$ where $3\leq k\leq N-1$ is not a divisor of $N$, in addition to $p\in(\frac{\ln3}{\ln2},2)$ for odd $N$. An additional problem to resolve is classifying all \textit{possible} minima for even $p\leq4\lfloor\frac{N}{2}\rfloor-2$. We include our contributions (see \cref{Our Contributions}) in \cref{p minima table} as the last few rows, which settle many of these remaining cases.

\subsection{Main Contributions for the $p$-Frame Potentials in $d=2$}\label{Our Contributions}

For the remainder of the paper, we consider only the case $d=2$, that is, $S^1\subset\mathbb{R}^2$ is the unit circle. As mentioned above, \cite{bilyk} and \cite{pf_d2} together show that the projective $N$-gon $X^{(h)}_N$ is the unique minimizer of the $p$-frame potential for all $p\geq 2N-4$ and is a (perhaps not unique) minimizer for even $p\leq4\lfloor\frac{N}{2}\rfloor-2$. Our contributions cover half of the remaining range in $p$ for each $N$, as well as all even $p$. We state our main results in \cref{Main Theorem A,Main Theorem B} below and develop the requisite technical machinery in \cref{Technical Machinery} to then provide the proofs in \cref{Proof of the Main Results}.
\begin{theorem}\label{Main Theorem A}
    Let $N\geq5$, and set $m=\lfloor N/2\rfloor$. For any $2m\leq p<2N-2$, the unique minimizer of the $p$-frame potential on $S^1$ with $N$ points is $X^{(h)}_N$.
\end{theorem}
In addition, we fully resolve the question of uniqueness for the remaining even $p$.
\begin{theorem}\label{Main Theorem B}
    Let $N\in\mathbb{N}$, and set $m=\lfloor N/2\rfloor$. For any even $p$ with $2\leq p\leq 2m-2$, there are uncountably many minima of the $p$-frame potential on $S^1$. For even $p\geq2m$, the unique minimizer is $X_N^{(h)}$.
\end{theorem}
To summarize, our contributions together with the existing results cover everything \textit{except}
$$p\in\paren{2,2\bigg\lfloor\frac{N}{2}\bigg\rfloor}\setminus\bigg(2\mathbb{N}\cup\set{(2k-4,2k-2): k\,|\,N}\bigg),\text{ and }p\in\paren{\frac{\ln3}{\ln2},2}\text{ for odd }N.$$
\begin{table}[ht]
\centering
\footnotesize
\caption{Summary of Proven Minima for $\mathbf{p}$-Frame Potentials}
\label{p minima table}
\begin{tabular}{|c|c|c|c|c|c|}
\hline
$\mathbf{d}$ & $\mathbf{N}$                                                     & $\mathbf{p}$                             & \textbf{Configuration}                                                                                            & \textbf{Unique}                                                              & \textbf{Ref}         \\ \hhline{|=|=|=|=|=|=|}
$d$          & $\set{1,\ldots,d}$                                               & $p$                                      & Subset of orthonormal basis                                                                                       & Yes                                                                          &                      \\ \hline
$d$          & When exists                                                            & $2k,\ k\in\mathbb{N}$                                  & Projective $k$ design                                 & Unknown                                                                          & \cite{pf_d2}          \\ \hline
$d$          & When exists                                                      & $[2,\infty)$                             & Equiangular tight frame                                                                                           & Sometimes                                                                    & \cite{EhlerOkoudjou} \\ \hline
$d$          & $d+1$                                                            & $(0,2)$                                  & Lifted simplices                                 & Yes                                                                          & \cite{xuxu}          \\ \hline
$d$          & \begin{tabular}[c]{@{}c@{}}$nk$,\\ when $n$ permits\end{tabular} & $[2M-2,2M]$                              & Tight projective $M$-design                                                                                       & \begin{tabular}[c]{@{}c@{}}$p\in(2M-2,2M)$,\\ if design is unique\end{tabular}                                                            & \cite{bilyk}         \\ \hline
$d$          & $\set{d,\ldots,2d-1}$                                            & $[1,1+\epsilon]$                         & \begin{tabular}[c]{@{}c@{}}Subset of two copies\\ of orthonormal basis\end{tabular}                               & Yes                                                                          & \cite{glazyrinPark}  \\ \hline
$2$          & $2k+1$                                                           & $(0,\ln3/\ln2)$                          & \begin{tabular}[c]{@{}c@{}}$k$ copies of orthonormal\\ basis with $1$ additional\\ vector from basis\end{tabular} & Yes                                                                          & \cite{benavOkoudjou} \\ \hline
$2$          & $N$                                                              & $(4\lfloor\frac{N}{2}\rfloor-2,\infty)$  & \begin{tabular}[c]{@{}c@{}}Projective $N$-gon\end{tabular}                           & Yes                                                                          & \cite{pf_d2}         \\ \hline
$2$          & $N$                                                              & Even $p\leq4\lfloor\frac{N}{2}\rfloor-2$ & \begin{tabular}[c]{@{}c@{}}Projective $N$-gon\end{tabular}                           & \begin{tabular}[c]{@{}c@{}}Unknown\end{tabular} & \cite{pf_d2}         \\ \hline
$2$          & $4$                                                              & $(2,\infty)$ & \begin{tabular}[c]{@{}c@{}}Projective $4$-gon\end{tabular}                           & \begin{tabular}[c]{@{}c@{}}Yes\end{tabular} & \cite{pf_d2}       \\ \hhline{|=|=|=|=|=|=|}
$2$          & $N$ & $[2\lfloor\frac{N}{2}\rfloor,2N-2)$                                                                                  & Projective $N$-gon                                                                                      & Yes                                                                          &  \cref{Main Theorem A}                    \\  \hline
$2$          & $N$ & Even $p\leq 2\lfloor N/2\rfloor-2$                                                                                  & Projective $(p/2)$-design                                                                                     & No                                                                          &  \cref{Main Theorem B}                    \\  \hline $2$          & $N$ & Even $p\geq 2\lfloor N/2\rfloor$                                                                                  & Projective $N$-gon                                                                                     & Yes                                                                          &  \cref{Main Theorem B}                    \\  \hline
\end{tabular}
\end{table}
\subsection{Main Results for Generic Potentials}
\cref{Main Theorem A,Main Theorem B} follow from a more general framework that apply for Lipschitz $f\in \mathrm{Lip}[-1,1]$, not just the $p$-frame potentials. We define the \textit{regular $N$-gon}

\vspace{-5mm}
$$X_N:=\set{\paren{\cos\paren{\frac{2\pi j}{N}},\sin\paren{\frac{2\pi j}{N}}}:j\in\set{0,1,\ldots,N-1}}$$

\vspace{-1mm}
and devise a sufficient condition on $f$ for $X_N$ to be the unique minimizing configuration of $E_f$.
\begin{theorem}\label{Main Theorem C}
    Let $N\geq2$ and fix $m:=\lfloor N/2\rfloor.$ Given $f\in\mathrm{Lip}[-1,1]$, denote by $\widehat{f}_k$ the $k$th Chebyshev coefficient of $f$. Suppose $\widehat{f}_k>0$ for all $1\leq k\leq m$. Let $a_{j,m}$ be as in \eqref{most general ajm} and define
    $$A_1:=\set{k:\widehat{f}_k>0\text{ and }N\,|\,k},\ A_2:=\set{k:\widehat{f}_k<0\text{ and }N\text{ does not divide }k}.$$
    Define $\displaystyle\widehat{f}_{\text{min}}:=\min_{1\leq k\leq m}\widehat{f}_k$, and let $n_k$ be the smallest integer $n$ such that $k=Nn+r$ with integer $\abs{r}\leq m$. Let $r_k=\abs{k-Nn_k}$. If both
    \begin{equation*}
        \sum_{k\in A_1\cup A_2}\paren{\sum_{j=1}^m\frac{|\widehat{f}_k|}{\widehat{f}_j}\paren{\delta_{r_k,j}+2Nn_ka_{j,m}}^2}<1\qquad\text{and}\qquad
        \sum_{k\in A_1\cup A_2}|\widehat{f}_k|<\frac{\widehat{f}_{\text{min}}}{N^2},
    \end{equation*}
    then $X_N$ is the unique minimizer of the $f$-energy across all $N$ point configurations on $S^1$.
\end{theorem}
The proof of \cref{Main Theorem C} can be found in \cref{Proof of the Main Results}.

The rest of the paper is organized as follows: in \cref{Technical Machinery} we develop the requisite ideas necessary to show the proofs of \cref{Main Theorem A,Main Theorem B,Main Theorem C}. In \cref{Proof of the Main Results} we provide the proofs, with \cref{Main Theorem A} requiring a programming component to exhaust a finite number of certain combinations of $N$ and $p$. \cref{Appendix A} details this part of the proof, including the exact methods used to guarantee rigor via computer arithmetic.

\section{Technical Machinery}\label{Technical Machinery}

\subsection{Bounding Higher Moments Using Newton's Identities}
When $d=2$, it will simplify notation greatly if we identify $S^1\subset\mathbb{R}^2$ with $S^1\subset\mathbb{C}$ given by $\set{x:\abs{x}=1}.$ As the introduction intimated, \eqref{gegenbauer decomposition} is carried out in greater detail in \cite[Section~1.6]{daiXu} when $d=2$. For our purposes, it suffices to note that $\dim V_n=2$ for $n\geq1$, and an orthonormal basis of $V_n$ with respect to the uniform measure on the circle $d\theta/2\pi$ is given by $\set{\sqrt{2}\cos(n\theta),\sqrt{2}\sin(n\theta)}$. Thus if for each $x\in X$ we write $x=e^{i\theta_x}$,
\begin{align*}
    \frac{1}{\dim V_n}\sum_{k=1}^{\dim V_n}\widehat{f}_n\abs{\sum_{x\in X}Y_{n,k}(x)}^2&=\frac{\widehat{f}_n}{2}\paren{2\abs{\sum_{x\in X}\cos(nx)}^2+2\abs{\sum_{x\in X}\sin(nx)}^2}\\
    &=\widehat{f}_n\abs{\sum_{x\in X}e^{in\theta_x}}^2.
\end{align*}
We therefore consider $X\subset\mathbb{C}$ and define the \textit{$n$th power sum of $X$} as $S_n(X):=\sum_{x\in X}e^{in\theta_x}$, enabling us to rewrite \eqref{gegenbauer decomposition} as
\begin{equation}\label{chebyshev decomposition}
    E_f(X)=\sum_{n\geq0}\widehat{f}_n\abs{\sum_{x\in X}e^{in\theta_x}}^2=N^2\widehat{f}_0+\sum_{n\geq1}\widehat{f}_n\abs{S_n(X)}^2.
\end{equation}
This again presupposes that $\widehat{f}_n$ is absolutely convergent, but as shown in \cite{trefethen}, in $d=2$ it suffices that $f$ is a Lipschitz function on $[-1,1]$. This essentially decouples information about the potential $f$ from information about the configuration $X$. In some ways this may appear worse as an optimization problem as we are exchanging our search space of finitely many points on the circle for infinitely many $S_n(X)$. However, once $N$ is fixed, we will see that knowing the exact values of $S_n(X)$ for $1\leq n\leq \lfloor N/2\rfloor$ will completely determine $S_n(X)$ for all higher values of $n$. This still is hardly an improvement as we now have $2\lfloor N/2\rfloor$ real parameters to control. Worse yet, the problem of reconstructing $X$ from $\set{S_n(X)}$ is highly nontrivial. In fact, many arbitrarily stipulated $\set{S_n(X)}$ are not satisfiable by any $X\subset S^1$. This too is surmountable; following the work in \cite{HONG1982255}, the only way that $S_n(X)=0$ for $1\leq n\leq N-1$ for an $N$ point configuration $X$ is if $X=X_N$. This is the crux of the argument which proves \cref{Main Theorem C}; we show that $S_n(X)=0$ for enough $n$ by showing that any negative contribution from $\widehat{f}_n\abs{S_n(X)}^2$ to \eqref{chebyshev decomposition} when $\widehat{f}_n<0$ is offset by a more positive contribution from $\widehat{f}_j\abs{S_j(X)}^2$ for $1\leq j\leq\lfloor N/2\rfloor$.

For the sake of completeness and as similar techniques will later be used in this section, we replicate the arguments in \cite{HONG1982255} that show the uniqueness of the $S_n(X)$ that force $X=X_N$. We start by defining the \textit{$k$th elementary symmetric polynomial} in $x_1,\ldots,x_N\in\mathbb{C}$ as
$$e_k(X):=\sum_{1\leq j_1<\ldots<j_k\leq N}x_{j_1}x_{j_2}\ldots x_{j_k}$$
with the convention that $e_0(X)=1$ and note that
\begin{equation}\label{unimodular roots}\prod_{k=1}^N(z-x_k)=z^N-e_1(X)z^{N-1}+\ldots+(-1)^{N-1}e_{N-1}(X)z+(-1)^Ne_N(X).\end{equation}
Newton's identities (see, e.g., \cite{MR1186460}) assert that
\begin{equation}\label{newton's identities}
(-1)^{k+1}ke_k(X)=\sum_{j=0}^{k-1}(-1)^je_j(X)S_{k-j}(X).\end{equation}
As $E_f$ is invariant under orthogonal transformations, we are free to choose a rotation of $X$ such that the algebra simplifies nicely.
\begin{proposition}\label{symmetric e_j(X)}
    Let $X=\set{x_1,\ldots,x_N}\subset S^1$ and rotate $X$ if necessary so that $e_N(X)=1.$ Then $e_k(X)=\overline{e_{N-k}(X)}$ for all $k\in\set{0,\ldots,N}.$
\end{proposition}
\begin{proof}
As $1=e_N(X)=x_1\ldots x_N,$
    \begin{align*}
        e_{k}(X)&=\sum_{1\leq j_1<\ldots<j_k\leq N}x_{j_1}x_{j_2}\ldots x_{j_k}=\sum_{1\leq j_1<\ldots<j_n\leq N}\frac{x_{j_1}x_{j_2}\ldots x_{j_n}}{x_1\ldots x_N}\\
        &=\sum_{1\leq j_1<\ldots<j_{N-k}\leq N}\frac{1}{x_{j_1}\ldots x_{j_{N-k}}}=\sum_{1\leq j_1<\ldots<j_{N-k}\leq N}\overline{x_{j_1}}\ldots\overline{x_{N-j}}=\overline{e_{N-k}(X).}
    \end{align*}
\end{proof}
We see immediately from \eqref{newton's identities} that $S_j(X)=0$ for $j\in\set{1,\ldots,t}$ if and only if $e_j(X)=0$ for $j\in\set{1,\ldots,t}$, and --- by the discussion at the beginning of this section --- if and only if $X$ is a $t$-design. Applying \cref{symmetric e_j(X)}, we conclude that $S_j(X)=0$ for $j\in\set{1,\ldots,\lfloor N/2\rfloor}$ if and only if $e_j(X)=0$ for all $j\in\set{1,\ldots,N-1}$ if and only if $S_j(X)=0$ for all $j\in\set{1,\ldots, N-1}$, and therefore --- by \eqref{unimodular roots} --- if and only if $X$ consists of the roots of $z^N+(-1)^N$, which forces (up to rotation) $X=X_N$.

The authors of \cite{HONG1982255} further establish that there exist uncountably many $t$-designs when $N\geq2t+2,$ equivalently, $\lfloor N/2\rfloor-1\geq t$. We summarize this and the above discussion with the following lemma.
\begin{lemma}\label{unique N-gon}
    If $X\subset\ S^1$ is any $N$ point configuration such that $S_j(X)=0$ for $1\leq j\leq\lfloor N/2\rfloor$, then $X$ is a regular $N$-gon. If instead all we know is that $S_j(X)=0$ for $j\in\set{1,\ldots,k}$ where $k<\lfloor N/2\rfloor$, then uncountably many $X$ (not similar via an orthogonal transformation) can satisfy the criteria.
\end{lemma}
We can modify their results to address the case when we only have approximations of the $j$th power sums $S_j(X)$ due to the fact that they are continuous in the variables $x_1,\ldots, x_N$; supposing instead that $\abs{S_j(X)}<\epsilon$ for some small $\epsilon>0$ for sufficiently many $j$, then we can still conclude that $S_j(X)$ behaves like $S_j(X_N)$ for large $k$. Again supposing that $e_N(X)=1$, for the sake of notation write $m=\lfloor N/2\rfloor$. Substituting $z=x$ for any $x\in X$, rearranging \eqref{unimodular roots} yields
\begin{equation}\label{x^N and e_k}
    \abs{x^N+(-1)^N}\leq\sum_{j=1}^{N-1}\abs{e_j(X)}\leq\sum_{j=1}^m2\abs{e_j(X)}.
\end{equation}
For any $n,r\in\mathbb{N}$, because $\abs{x^N}=1$ we have
\begin{equation*}
    \abs{x^{Nn+r}-(-1)^{Nn+n}x^r}\leq\abs{x^r}\abs{x^{Nn}-(-1)^{Nn+n}}\leq n\abs{x^r}\abs{x^{N}+(-1)^{N}}\leq2n\sum_{j=1}^m\abs{e_j(X)}.
\end{equation*}
Summing over the $x\in X$, we have
\begin{equation*}
    \abs{S_{Nn+r}(X)-(-1)^{Nn+n}S_{r}(X)}\leq2Nn\sum_{j=1}^m\abs{e_j(X)}
\end{equation*}
from which we deduce that
\begin{equation}\label{S Nn+r}
    \abs{S_{Nn+r}(X)}\leq\abs{S_r(X)}+2Nn\sum_{j=1}^m\abs{e_j(X)}.
\end{equation}
Because $\abs{S_{Nn+r}(X_N)}=N$ if and only if $r=0$ and in the proof of \cref{Main Theorem C} we want to bound $\abs{\abs{S_{Nn+r}(X)}^2-\abs{S_{Nn+r}(X_N)}^2}$, we must deal with two cases separately: the inequality $\abs{S_{Nn+r}(X)}<\abs{S_{Nn+r}(X_N)}$ may only occur when $r=0$, which we handle in \cref{r=0 case}. Otherwise, $r\neq0$ and $\abs{S_{Nn+r}(X)}\geq 0=\abs{S_{Nn+r}(X_N)}$, which we handle here. 

Note that the derivation of \eqref{S Nn+r} is equally valid if we replace $r$ with $-r$. As $\abs{S_r(X)}=\abs{S_{-r}(X)}$, we may handle the case of $S_{Nn+r}(X)$ and $S_{Nn-r}(X)$ simultaneously. In \cref{sum h_k} we will show that $\sum_{j=1}^m\abs{e_j(X)}\leq\sum_{j=1}^ma_{j,m}\abs{S_j(X)}$ for some coefficients $a_{j,m}$. Thus \eqref{S Nn+r} becomes
\begin{align*}
    \abs{S_{Nn\pm r}(X)}\leq\sum_{j=1}^m\paren{\delta_{r,j}+2Nna_{j,m}}\abs{S_j(X)}
\end{align*}
where $\delta_{r,j}=1$ if $r=j$ and $0$ otherwise. Supposing $\widehat{f}_j>0$ for all $j\in\set{1,\ldots,m}$, applying weighted Cauchy-Schwartz,
\begin{align}\label{r not0 cauchy-schwartz}
    \abs{S_{Nn\pm r}(X)}^2\leq\paren{\sum_{j=1}^m\frac{\paren{\delta_{r,j}+2Nna_{j,m}}^2}{\widehat{f}_j}}\paren{\sum_{j=1}^m\widehat{f}_j\abs{S_j(X)}^2}.
\end{align}
We now show that the $r=0$ case is bounded by the same expression, which requires a different proof as $\abs{S_0(X)}=N$. We start with a form of the variance identity for complex random variables.
\begin{proposition}\label{r=0 case}
    For any set $X=\set{x_j}_{j=1}^N\subset S^1$ and $z\in\mathbb{C}$,
    $$N^2-\abs{\sum_{x\in X}x}^2\leq N\sum_{x\in X}\abs{x-z}^2.$$
\end{proposition}
\begin{proof}
    We first show
    $$N^2-\abs{\sum_{x\in X}x}^2=N\sum_{x\in X}\abs{x-\frac{1}{N}\sum_{x\in X}x}^2,$$
    from which the desired inequality holds as the mean minimizes the sum of squared errors. Indeed,
    \begin{align*}
        N\sum_{x\in X}\abs{x-\frac{1}{N}\sum_{y\in X}y}^2&=\frac{1}{N}\sum_{x\in X}\abs{\sum_{y\in X}(x-y)}^2\\
        &=\frac{1}{N}\sum_{x\in X}\paren{\sum_{y\in X}(x-y)\sum_{w\in X}(\overline{x}-\overline{w})}\\
        &=\frac{1}{N}\sum_{w,x,y\in X}\paren{\abs{x}^2-\overline{x}y-x\overline{w}+y\overline{w}}\\
        &=N^2-\sum_{x,y\in X}x\overline{y}=N^2-\abs{\sum_{x\in X}x}^2.
    \end{align*}
\end{proof}
\vspace{-3mm}
Using \cref{r=0 case} with $\set{x^{Nn}}_{x\in X}$ and $z=(-1)^{Nn+n}$,
\begin{align*}
    N^2-\abs{S_{Nn}(X)}^2\leq N\sum_{x\in X}\abs{x^{Nn}-(-1)^{Nn+n}}^2\leq N\sum_{x\in X}\paren{n\abs{x^{N}+(-1)^{N}}}^2\leq\paren{2nN\sum_{j=1}^{m}\abs{e_j(X)}}^2,
\end{align*}
with the last inequality following from \eqref{x^N and e_k}. Again by \cref{sum h_k} and weighted Cauchy-Schwartz,
\begin{equation}\label{r=0 cauchy-schwartz}
N^2-\abs{S_{Nn}(X)}^2\leq\paren{2nN\sum_{j=1}^ma_j\abs{S_j(X)}}^2\leq \paren{\sum_{j=1}^m\frac{\paren{\delta_{r,j}+2nNa_{j,m}}^2}{\widehat{f}_j}}\paren{\sum_{j=1}^m\widehat{f}_j\abs{S_j(X)}^2}.
\end{equation}
We now construct and bound the coefficients $a_{j,m}$ in the sum $\sum_{j=1}^m\abs{e_j(X)}$ using Newton's identities, completing the justification of \eqref{r not0 cauchy-schwartz} and \eqref{r=0 cauchy-schwartz}. 
\begin{proposition}\label{sum h_k}
    Set $m=\lfloor N/2\rfloor$ and suppose $\abs{S_j(X)}\leq1$ for all $j\in\set{1,\ldots,m}$. Then there exist constants $a_{j,m}$ such that
    $$\sum_{j=1}^m\abs{e_j(X)}\leq \sum_{j=1}^ma_{j,m}\abs{S_j(X)}.$$
\end{proposition}
\begin{proof}
For an in-depth justification of the properties we use for the elementary symmetric polynomials, see \cite{MR1354144}. The $j$th elementary symmetric polynomial can be written as a sum of monomials of degree $j$ in the variables $S_1(X),\ldots,S_m(X)$. Specifically, the coefficients can be obtained explicitly as sums over multiindex sets: let
\begin{align*}G_j&:=\set{\alpha=(\alpha_1,\ldots,\alpha_m):\sum_kk\alpha_k=j,\ \alpha_k\in\mathbb{N}}\\
H_m&:=\bigcup_{j=1}^mG_j=\set{\alpha=(\alpha_1,\ldots,\alpha_m):1\leq\sum_kk\alpha_k\leq m,\ \alpha_k\in\mathbb{N}}.
\end{align*}
We see by \cite[Equation 2.14]{MR1354144}, for some function $\epsilon(\alpha)$,
\begin{align*}
    e_j(X)&=\sum_{\alpha\in G_j}\prod_{k=1}^m(-1)^{\epsilon(\alpha)}\frac{S_k(X)^{\alpha_k}}{\alpha_k!\,k^{\alpha_k}}.
\end{align*}
Letting $S_j:=S_j(X)$,
\begin{align}\label{initial bound on e_k}
    \sum_{j=1}^m\abs{e_j(X)}&\leq\sum_{\alpha\in H_m}\prod_{k=1}^m\frac{S_k^{\alpha_k}}{\alpha_k!\,k^{\alpha_k}}.
\end{align}
Letting $S^\alpha:=\prod_{k=1}^m S_k^{\alpha_k}$, by the assumption $S_k\leq 1$ for all $k$ we see that $S^{\alpha}\leq S_j$ where $j$ is any index such that $\alpha_j\neq0$. It will be advantageous in future estimates to bound the coefficients on $S^\alpha$ in terms of the \textit{smallest} such $j$ that $\alpha_j\neq0$. Denote by $j(\alpha)$ the smallest index $j$ such that $\alpha_j\neq0$ so that \eqref{initial bound on e_k} becomes
\begin{align*}
    \sum_{j=1}^m\abs{e_j(X)}&\leq\sum_{\alpha\in H_m}\paren{\prod_{k=1}^m\frac{1}{\alpha_k!\,k^{\alpha_k}}}S_{j(\alpha)}.
\end{align*}
Defining
\begin{equation}\label{most general ajm}
    a_{j,m}:=\sum_{\substack{\alpha\in H_m\\j(\alpha)=j}}\prod_{k=1}^m\frac{1}{\alpha_k!\,k^{\alpha_k}},
\end{equation}
we are done.
\end{proof}
When $m$ is reasonably small, it is computationally feasible to explicitly write out the set of multiindices $H_m$. This form of $a_{j,m}$, however, will be insufficient for our purposes as we deal with arbitrarily large $m$ in \cref{Main Theorem A}. We therefore create a crude upper bound on $a_{j,m}$ without needing to compute $H_m$.
\begin{proposition}\label{simple ajm}
	Let $a_{j,m}$ be as in \eqref{most general ajm}. If $j>\frac{m}{2}$, then $a_{j,m}=\frac{1}{j}$. Otherwise,
$$a_{j,m}\leq \frac{1}{4\sqrt{3}}e^{\pi\sqrt{2m/3}}.$$
\end{proposition}
\begin{proof}
Let $H_m$ and $j(\alpha)$ be as in \cref{sum h_k}. We begin by defining
$$H_m^j:=\set{\alpha\in H_m:j(\alpha)=j}=\set{\alpha\in H_m:\alpha_\ell=0\text{ for all } 1\leq\ell<j \text{, and }\alpha_j\geq1},$$
We may rewrite \eqref{most general ajm} as
\begin{equation}\label{intermediate ajm bound}
a_{j,m}=\sum_{\alpha\in H_m^j}\prod_{k=1}^m\frac{1}{\alpha_k!\,k^{\alpha_k}}\leq\sum_{\alpha\in H_m^j}\frac{1}{j}=\frac{|H_m^j|}{j}.
\end{equation}
When $j>\frac{m}{2}$, the only $\alpha\in H_m^j$ is $\alpha=(0,\ldots,0,1,0,\ldots)$, the multiindex with a $1$ in the $j$th position. In this case \eqref{intermediate ajm bound} simplifies to $a_{j,m}\leq\frac{1}{j}.$

When $j\leq\frac{m}{2}$, denote by $p(k)$ the partition function, that is, the number of distinct partitions of $k$. By the definition of $H_m$, we see that $|H_m^j|\leq|H_m|=\sum_{k=1}^mp(k)$. As $p(k)$ is monotone increasing, we may primitively bound $|H_m|\leq m\,p(m)$. Given work done in \cite{Banerjee2022New}, we may conclude
$$|H_m|\leq m\,p(m)\leq\frac{1}{4\sqrt{3}}e^{\pi\sqrt{2m/3}}.$$
Thus \eqref{intermediate ajm bound} simplifies to
\begin{equation}\label{easier ek bound}
    a_{j,m}\leq \frac{|H_{m}^j|}{j}\leq|H_m|\leq\frac{1}{4\sqrt{3}}e^{\pi\sqrt{2m/3}}
\end{equation}
\end{proof}
These bounds are, to say the least, inefficient. They are, however, sufficient to show \cref{Main Theorem A} for large $N$. For the finitely many remaining $N$ for which we claim the theorem holds, we can instead explicitly compute $H_m$ and use the coefficients as defined in \eqref{most general ajm}; the details are carried out in \cref{Appendix A}.

\subsection{Projecting Functions on $\mathbb{RP}^1$ to $S^1$}\label{RP1 to S1}
In \cref{unique N-gon}, we were only able to show the uniqueness of the regular $N$-gon $X_N$ from its $j$th moments $S_j(X)$, not the uniqueness of the regular projective $N$-gon $X_n^{(h)}$ as claimed in \cref{Main Theorem A}. To address this, note that if $f$ is any even function, then as $E_f(X)$ is unchanged by replacing any individual $x\in X$ with $-x$, we may consider $f$ as a function on $\mathbb{RP}^{1}$. As $\mathbb{RP}^1\cong S^1$, we can work with a potential $\tilde{f}$ evaluated at the geodesic distances achieved by a configuration in $\mathbb{RP}^1$ and --- if we are able to conclude it is minimized by $X_N$ in $\mathbb{RP}^1\cong S^1$ --- map back to a configuration on $S^1$ to show that $f$ is minimized by whatever the image of $X_N$ is under such a map. In what follows, we present an outline of the exposition more thoroughly explained in \cite{bilyk}. We can relate the standard Euclidean inner product $\iprod{x,y}$ between points $x,y\in S^{1}$ with the geodesic distance $\theta(x,y)$ in $\mathbb{RP}^{1}$ by the equation
$$\cos\theta(x,y)=2\abs{\iprod{x,y}}^2-1.$$
Thus if we want to write $E_f(X)=E_{\tilde{f}}(\tilde{X})$ where $\tilde{X}$ is the image of $X\subset S^{1}$ in $\mathbb{RP}^{1}$, observing that
\begin{align*}
    E_f(X)=\sum_{x,y\in X}f(\iprod{x,y})=\sum_{x,y\in X}\tilde{f}\paren{2\abs{\iprod{x,y}}^2-1}=\sum_{\tilde{x},\tilde{y}\in\tilde{X}}\tilde{f}(\cos\theta(\tilde{x},\tilde{y}))=E_{\tilde{f}}(\tilde{X})
\end{align*}
we conclude $\tilde{f}(t)=f\paren{\sqrt{\frac{1+t}{2}}}$. If we suppose our original configuration $X$ consists only of points $x$ such that $x=e^{i\theta}$ with $0\leq\theta<\pi$, we obtain a bijection between $N$-point configurations in $S^1$ and $N$-point subsets configurations in $\mathbb{RP}^1\cong S^1$ by the mapping $x\mapsto x^2.$ Thus we henceforth work with the \textit{projective $p$-frame potential}
$$f(t):=\paren{\frac{1+t}{2}}^{p/2},$$
where now $x\in X$ are such that $x=e^{i\theta}$ with $0\leq\theta<2\pi.$ If we show the regular $N$-gon $X_N$ is the optimal configuration for the projective $p$-frame potential, we've therefore shown that $X_N^{(h)}$ is the optimal configuration for the $p$-frame potential.

\subsection{Chebyshev Coefficients of the $p$-Frame Potentials}
We now consider the projective $p$-frame potential $f(t)=\paren{\frac{1+t}{2}}^{p/2}$. When expanding $f$ in terms of the Chebyshev polynomials, it will be helpful to think of $\widehat{f}_n$ as a function of $p$. To that extent, let $\widehat{f}_n(p)$ denote the $n$th Chebyshev coefficient on the projective $p$-frame potential, that is,
$$\widehat{f}_n(p):=\frac{2}{\pi}\int_{-1}^1f(t)C_n(t)(1-t^2)^{-1/2}\,dt,$$
where $C_n(t)$ is the $n$th Chebyshev polynomial, recalling that $C_n(\cos(t))=\cos(nt)$.
\begin{proposition}\label{chebyshev coefficients}
For $p>0$ and $n\geq1$, we have $\displaystyle\widehat{f}_n(p)=C_p\prod_{k=0}^{n-1}\frac{p-2k}{p+2k+2}$ for a constant $C_p>0$ depending only on $p$.
\end{proposition}
\begin{proof}
With the change of variables $t=\cos(-2u)$,
\begin{align*}
    \frac{2}{\pi}\int_{-1}^1f(t)C_n(t)(1-t^2)^{-1/2}\,dt=\frac{4}{\pi}\int_0^{\pi/2}\cos^p(u)\cos(2nu)\,du.
\end{align*}
By the formula for Euler's reciprocal beta function (see, e.g., \cite[Equation 5.12.5]{NIST:DLMF}),
\begin{align*}
    \frac{4}{\pi}\int_0^{\pi/2}\cos^p(u)\cos(2nu)\,du
    &=\frac{1}{2^{p-1}}\cdot\frac{\Gamma(p+1)}{\Gamma\paren{\frac{p}{2}+1+n}\Gamma\paren{\frac{p}{2}+1-n}}
\end{align*}
By the multiplication property for the Gamma function,
\begin{align*}
    \frac{\Gamma\paren{\frac{p}{2}+1}}{\Gamma\paren{\frac{p}{2}+1-n}}=\prod_{k=0}^{n-1}\paren{\frac{p}{2}-k}\qquad\text{and}\qquad\frac{\Gamma\paren{\frac{p}{2}+1+n}}{\Gamma\paren{\frac{p}{2}+1}}=\prod_{k=0}^{n-1}\paren{\frac{p}{2}+1+k}.
\end{align*}
Rearranging, we see
\begin{align*}
    \widehat{f}_n(p)=\frac{1}{2^{p-1}}\cdot\frac{\Gamma(p+1)}{\Gamma\paren{\frac{p}{2}+1}^2}\prod_{k=0}^{n-1}\frac{p-2k}{p+2k+2}.
\end{align*}
Letting $\displaystyle C_p=\frac{1}{2^{p-1}}\cdot\frac{\Gamma(p+1)}{\Gamma\paren{\frac{p}{2}+1}^2}$, we see $C_p>0$, as desired.
\end{proof}
In particular, for $p\not\in2\mathbb{N}$ we see that $\widehat{f}_n(p)>0$ for all $n\leq\lfloor\frac{p}{2}\rfloor+1$ subsequently followed by alternating signs in $n$. In this sense, the minimizer of the $p$-frame potential is encouraged to have moments $\abs{S_n(X)}\approx0$ for small $n$ while most strongly encouraged to have $\abs{S_n(X)}\approx N$ (the largest possible $S_n(X)$ for an $N$-point configuration on $S^1$) for $n=\lfloor\frac{p}{2}\rfloor+2.$

The following corollaries will be important in removing the dependence on any particular value of $p$, allowing subsequent proofs to be formulated as statements about the $m$ such that $2m\leq p<2(m+1).$ 
\begin{corollary}\label{p ratio}
    Let $2m\leq p<2(m+1)$ where $m\in\mathbb{N}$. If $j\leq m+1<k$, then
    $$\frac{|\widehat{f}_k(p)|}{\widehat{f}_j(p)}\leq\paren{\prod_{\ell=j}^m\frac{m+1-\ell}{m+2+\ell}}\paren{\prod_{\ell=m+1}^{k-1}\frac{\ell-m}{m+\ell+1}}$$
\end{corollary}
\begin{proof}
    First note that $\widehat{f}_j(p)>0$. \cref{chebyshev coefficients} gives
    \begin{equation*}\label{actual ratio}\frac{|\widehat{f}_k(p)|}{\widehat{f}_j(p)}=\paren{\prod_{\ell=j}^m\frac{p-2\ell}{p+2\ell+2}}\paren{\prod_{\ell=m+1}^{k-1}\frac{2\ell-p}{p+2\ell+2}}.\end{equation*}
    Observe that $\frac{p-2\ell}{p+2\ell+2}$ is monotonically increasing in $p$ for each fixed $\ell\leq m$ and is therefore no greater than the value at $p=2(m+1)$. Similarly, $\frac{2\ell-p}{p+2\ell+2}$ is monotonically decreasing in $p$ for each fixed $\ell\geq m+1$ and is therefore maximized at $p=2m$.
\end{proof}
Appealing to \cref{unique N-gon}, as the first $\lfloor\frac{p}{2}\rfloor+1$ consecutive coefficients $\widehat{f}_n(p)$ are positive, it would be natural to suspect that if $\lfloor\frac{N}{2}\rfloor\leq\lfloor\frac{p}{2}\rfloor+1$, that is, $p\geq N-3$ if $N$ is odd and $p\geq N-2$ if $N$ is even, then the projective $N$-gon would minimize the $p$-frame potential. This in fact appears to be the case according to numerical experimentation, but our proof technique relies on the series given by \cref{large epsilon tail} being small. Due to the rate of decay of the coefficients demonstrated in \cref{chebyshev coefficients}, we can only show this when looking at the ratio between Chebyshev coefficients at least two indices apart, and, hence, need at least $\lfloor\frac{N}{2}\rfloor+1$ many consecutive positive Chebyshev coefficients. 

We are now in a position to prove one of the series bounds in \cref{Main Theorem A}. Limiting our attention to the open cases $N\geq5$ reduces the number of edge cases that we need to check in \cref{large epsilon tail}. Together with the lower bound we use on $p$, this also ensures the projective $p$-frame potential is Lipschitz. The upper bound $p<2N-2$ is not the sharpest possible bound for our techniques, but it does simplify the exposition; in principle our proof could be extended in a straightforward way to account for $p$ up to a slightly larger upper bound, but for such $p$ we already know that $X_N^{(h)}$ is the minimizer (see \cref{p minima table}).
\begin{lemma}\label{large epsilon tail}
    Let $N\geq5$ and set $m:=\lfloor N/2\rfloor$. Let $2m\leq p<2N-2.$ Define
    $$A_1:=\set{k:\widehat{f}_k(p)>0\text{ and }N\,|\,k},\ A_2:=\set{k:\widehat{f}_k(p)<0\text{ and }N\text{ does not divide }k}.$$
    Then
    $$\sum_{k\in A_1\cup A_2}|\widehat{f}_k(p)|<\frac{\widehat{f}_m(p)}{N^2}.$$
\end{lemma}
\begin{proof}
    Let $2M\leq p<2(M+1)$ where $M\geq m$. For any index $k>M+1$, by \cref{p ratio}
    $$\frac{|\widehat{f}_k(p)|}{\widehat{f}_{m}(p)}\leq\paren{\prod_{\ell=m}^{M}\frac{M-\ell+1}{M+\ell+2}}\paren{\prod_{\ell=M+1}^{k-1}\frac{\ell-M}{M+\ell+1}}.$$
    Letting $r=\ell-m$ and $s=M-m$, we have
    \begin{align*}\prod_{\ell=m}^{M}\frac{M-\ell+1}{M+\ell+2}&=\frac{(s+1)!}{\prod_{r=0}^{s}(s+2m+r+2)}\leq\frac{1}{2m+2}.
    \end{align*}
    because as a function of $s$, the product is decreasing because $s+1<s+2m+2$ and is therefore no greater than its value at $s=0$, that is, $M=m$. It therefore suffices to show
    \begin{equation*}\sum_{k\in A_1\cup A_2}\paren{\frac{1}{2m+2}\prod_{\ell=M+1}^{k-1}\frac{\ell-M}{M+\ell+1}}N^2<1.\end{equation*}
    As $N\leq2m+1$, it suffices to show
    \begin{equation}\label{final epsilon tail}
        \sum_{k\in A_1\cup A_2}\paren{\prod_{\ell=0}^{k-M-2}\frac{\ell+1}{2M+\ell+2}}\frac{\paren{2m+1}^2}{2m+2}<1.
    \end{equation}
    To this extent, we in effect `undo' the simplification done to arrive at the product form of the Chebyshev coefficients and rewrite each product as an integral:
    \begin{align*}
        \prod_{\ell=0}^{k-M-2}\frac{\ell+1}{2M+\ell+2}=\frac{(k-M-1)!(2M+1)!}{(M+k)!}=(2M+1)\int_0^1x^{k-M-1}(1-x)^{2M}\,dx.
    \end{align*}
    Summing over the indices $k$ and applying Tonelli's theorem,
    \begin{align}\label{proper KM bound}
        \sum_{k\in A_1\cup A_2}\prod_{\ell=0}^{k-M-2}\frac{\ell+1}{2M+\ell+2}&=(2M+1)\int_0^1\sum_{k\in A_1\cup A_2} x^{k-M-1}(1-x)^{2M}\,dx.
    \end{align}
    Setting $2m\leq p<2N-2$ ensures $A_1\cup A_2\subset\set{M+2,M+3,\ldots}$. By summing over all $k\geq M+2$, we therefore always have the bound for \eqref{proper KM bound}
    \begin{align*}
        (2M+1)\int_0^1\sum_{k\in A_1\cup A_2} x^{k-M-1}(1-x)^{2M}\,dx&\leq(2M+1)\int_0^1\frac{x}{1-x}(1-x)^{2M}\,dx\\
        &=(2M+1)\frac{1}{(2M+1)(2M)}=\frac{1}{2M}.
    \end{align*}
    This is a decreasing function of $M$, and therefore is no greater than $\frac{1}{2(m+1)}$ for all $M\geq m+1$. Substituting this back into the left side of \eqref{final epsilon tail},
    \begin{align*}
        \sum_{k\in A_1\cup A_2}\paren{\prod_{\ell=0}^{k-M-2}\frac{\ell+1}{2M+\ell+2}}\frac{\paren{2m+1}^2}{2m+2}\leq\frac{(2m+1)^2}{(2m+2)^2}<1.
    \end{align*}
    We therefore need only handle the remaining case $M=m$ in \eqref{proper KM bound}. The cases where $k=m+3\in A_1\cup A_2$ are particularly constrained: it is never true that $\widehat{f}_{m+3}<0$, so $m+3\not\in A_2$ regardless of $N$, and the only way $N\,|\,(m+3)$ is if $N=5$ or $N=6$. In both cases $\widehat{f}_{m+3}>0$, so $m+3\in A_1$.
    
    Thus for $N\geq7$ may consider the sum over all indices $\set{m+2,m+4,m+5,m+6,\ldots}\supset A_1\cup A_2$ and improve the simple bound in \eqref{proper KM bound} by subtracting out the contribution from $k=m+3$:
    \begin{align*}
        (2m+1)\int_0^1\paren{\frac{x}{1-x}-x^{2}}(1-x)^{2m}\,dx&=\frac{1}{2m}-(2m+1)\int_0^1x^2(1-x)^{2m}\,dx\\
        &=\frac{1}{2m}-\frac{2}{(2m+3)(2m+2)},
    \end{align*}
    and substituting this bound in \eqref{final epsilon tail} one can verify the bound to be less than $1$ for $m\geq2$ via elementary calculus techniques. The only remaining cases are
    \begin{itemize}
        \item if $m=2$ and $N=5$. Then $A_1\cup A_2\subset\set{4,5,\ldots}\setminus\set{7,9}$
        \item if $m=3$ and $N=6$. Then $A_1\cup A_2\subset\set{5,6,\ldots}\setminus\set{8,10}$.
    \end{itemize}
    We can improve the simple bound in \eqref{proper KM bound} by subtracting out the contribution to the sum from the indices $k\in\set{7,9}$ for $m=2$ and $k\in\set{8,10}$ for $m=3$ and obtain the explicit upper bounds for \eqref{final epsilon tail}:
    \begin{align*}m=2\text{ and }N=5:&\quad\frac{25}{6}\paren{\frac{1}{4}-5\int_{0}^1x^4(1-x)^{4}\,dx-5\int_{0}^1x^6(1-x)^{4}\,dx}=\frac{25}6{\paren{\frac{1}{4}-\frac{1}{126}-\frac{1}{462}}},\\
    m=3\text{ and }N=6:&\quad\frac{49}{8}\paren{\frac{1}{6}-7\int_{0}^1x^4(1-x)^{6}\,dx-7\int_{0}^1x^6(1-x)^{6}\,dx}=\frac{49}8{\paren{\frac{1}{6}-\frac{1}{330}-\frac{1}{1716}}},
    \end{align*}
    both of which are less than $1$.
\end{proof}
The fact that the preceding lemma does not hold for $2m-2\leq p<2m$ is one of the only obstructions to showing the main theorem for the putatively optimal range $p\geq 2m-2.$

\section{Proof of the Main Results}\label{Proof of the Main Results}
Here, we cover the proofs of \cref{Main Theorem A,Main Theorem B,Main Theorem C}. For completeness, we restate the theorems given in the introduction.

\textbf{Theorem 1.3.} \textit{Let $N\geq2$ and fix $m:=\lfloor N/2\rfloor.$ Given $f\in\mathrm{Lip}[-1,1]$, denote by $\widehat{f}_k$ the $k$th Chebyshev coefficient of $f$. Suppose $\widehat{f}_k>0$ for all $1\leq k\leq m$. Let $a_{j,m}$ be as in \eqref{most general ajm} and define
    $$A_1:=\set{k:\widehat{f}_k>0\text{ and }N\,|\,k},\ A_2:=\set{k:\widehat{f}_k<0\text{ and }N\text{ does not divide }k}.$$
    Define $\displaystyle\widehat{f}_{\text{min}}:=\min_{1\leq k\leq m}\widehat{f}_k$, and let $n_k$ be the smallest integer $n$ such that $k=Nn+r$ with integer $\abs{r}\leq m$. Let $r_k=\abs{k-Nn_k}$. If both
    \begin{equation*}
        \sum_{k\in A_1\cup A_2}\paren{\sum_{j=1}^m\frac{|\widehat{f}_k|}{\widehat{f}_j}\paren{\delta_{r_k,j}+2Nn_ka_{j,m}}^2}<1\qquad\text{and}\qquad
        \sum_{k\in A_1\cup A_2}|\widehat{f}_k|<\frac{\widehat{f}_{\text{min}}}{N^2},
    \end{equation*}
    then $X_N$ is the unique minimizer of the $f$-energy across all $N$ point configurations on $S^1$.}
\begin{proof}
    We show that $E_f(X)-E_f(X_N)>0$ by partitioning $\set{k:k>m}=A_1\cup A_2\cup B_1\cup B_2$ where 
    $$B_1:=\set{k:\widehat{f}_k\leq0\text{ and }N\,|\,k},\ B_2:=\set{k:\widehat{f}_k\geq0\text{ and }N\text{ does not divide }k,\ k>m}.$$
    Let $X$ be any $N$ point configuration, and let $S_k:=\abs{S_k(X)}$. We note that $\abs{S_k(X_N)}=N$ if $N\,|\,k$ and $\abs{S_k(X_N)}=0$ otherwise. As $f$ is Lipschitz, expanding each term in \eqref{chebyshev decomposition} gives
    \begin{align*}
        E_f(X)-E_f(X_N)=&\sum_{k\geq1}\widehat{f}_k\paren{S_k^2-\abs{S_k(X_N)}^2}\\
        =&\sum_{k=1}^m\widehat{f}_kS_k^2-\sum_{k\in A_1}|\widehat{f}_k|(N^2-S_k^2)-\sum_{k\in A_2}|\widehat{f}_k|S_k^2\\
        &+\sum_{k\in B_1}|\widehat{f}_k|(N^2-S_k^2)+\sum_{k\in B_2}|\widehat{f}_k|S_k^2
    \end{align*}
    As $S_k^2\leq N^2$, the contribution from $k\in B_1\cup B_2$ is nonnegative, so
    \begin{align}\label{pre two cases}
        E_f(X)-E_f(X_N)\geq\sum_{k=1}^m\widehat{f}_kS_k^2-\sum_{k\in A_1}|\widehat{f}_k|(N^2-S_k^2)-\sum_{k\in A_2}|\widehat{f}_k|S_k^2.
    \end{align}
    At this point, we consider two separate cases. If $\sum_{k=1}^mS_k^2>1$, then
    \begin{align*}
        E_f(X)-E_f(X_N)\geq \widehat{f}_{\text{min}}-\sum_{k\in A_1}|\widehat{f}_k|N^2-\sum_{k\in A_2}|\widehat{f}_k|N^2>0
    \end{align*}
    by assumption. If $\sum_{k=1}^mS_k^2\leq1$, then using \eqref{r=0 cauchy-schwartz} when $k\in A_1$ and \eqref{r not0 cauchy-schwartz} when $k\in A_2$, \eqref{pre two cases} becomes
    \begin{align*}
        E_f(X)-E_f(X_N)&\geq\sum_{k=1}^m\widehat{f}_kS_k^2-\left[\sum_{k\in A_1\cup A_2}\paren{\sum_{j=1}^m\frac{|\widehat{f}_k|}{\widehat{f}_j}\paren{\delta_{r_k,j}+2Nn_ka_{j,m}}^2}\right]\paren{\sum_{k=1}^m\widehat{f}_kS_k^2}\\
        &=\paren{\sum_{k=1}^m\widehat{f}_kS_k^2}\paren{1-\sum_{k\in A_1\cup A_2}\paren{\sum_{j=1}^m\frac{|\widehat{f}_k|}{\widehat{f}_j}\paren{\delta_{r_k,j}+2Nn_ka_{j,m}}^2}}\\
        &\geq0
    \end{align*}
    by assumption, with equality holding if and only if $S_k(X)=0$ for all $1\leq k\leq m$, which by \cref{unique N-gon} holds if and only if $X=X_N$.
\end{proof}
\textbf{Theorem 1.1.} \textit{Let $N\geq5$, and set $m=\lfloor N/2\rfloor$. For any $2m\leq p<2N-2$, the unique minimizer of the $p$-frame potential on $S^1$ with $N$ points is $X^{(h)}_N$.}
\begin{proof}
    Suppose that $2M\leq p<2(M+1)$ and let $A_1$ and $A_2$ be as in \cref{Main Theorem C}. We show that the conditions of \cref{Main Theorem C} are met by the projective $p$-frame potential, from which we conclude by \cref{RP1 to S1} that $X_N^{(h)}$ minimizes the $p$-frame potential. By \cref{chebyshev coefficients}, we have $\widehat{f}_{\text{min}}(p)=\widehat{f}_m(p)$. \cref{large epsilon tail} shows that
    $$\sum_{k\in A_1\cup A_2}|\widehat{f}_k(p)|<\frac{\widehat{f}_{\text{min}}(p)}{N^2}.$$
    Thus all that remains to be shown is
    \begin{equation}\label{final inequality to show}
        \sum_{k\in A_1\cup A_2}\paren{\sum_{j=1}^m\frac{|\widehat{f}_k(p)|}{\widehat{f}_j(p)}\paren{\delta_{r_k,j}+2Nn_ka_{j,m}}^2}<1
    \end{equation}
    We first deal with large $m$. Recall that given $N$, setting $2m\leq p<2N-2$ ensures that $A_1\cup A_2\subset\set{M+2,M+3,\ldots}$. Recalling \cref{p ratio}, we therefore define
    $$w_{j,k}:=\paren{\prod_{\ell=j}^M\frac{M+1-\ell}{M+2+\ell}}\paren{\prod_{\ell=M+1}^{k-1}\frac{\ell-M}{M+\ell+1}}$$
    for $1\leq j\leq m$ and $k\geq M+2$. To show \eqref{final inequality to show}, it thus suffices to show
    \begin{equation}\label{main inequality}\sum_{k\geq M+2}\paren{\sum_{j=1}^mw_{j,k}\paren{1+2Nn_ka_{j,m}}^2}<1.\end{equation}
    By definition, $Nn_k\leq k+m.$ Write $k=M+1+s$ so the left side of \eqref{main inequality} is bounded above by
    \begin{equation}\label{first series}\sum_{s=1}^\infty\sum_{j=1}^mw_{j,{M+1+s}}\Big(1+2(M+m+1+s)a_{j,m}\Big)^2.\end{equation}
    It will be repeatedly useful to switch between several equivalent definitions of $w_{j,M+1+s}$:
    \begin{align*}
        w_{j,M+1+s}&=\frac{1}{\binom{2M+2}{M+1-j}}\cdot\frac{1}{\binom{2M+1+s}{s}}\\
        &=\left[(2M+3)\int_0^1x^{M-j+1}(1-x)^{M+j+1}\,dx\right]\left[(2M+1)\int_0^1x^s(1-x)^{2M}\,dx\right]\\
        &=:c_{M,j}\cdot d_{M,s}.
    \end{align*}
    Fix any $1\leq j\leq m$ and write $w_{j,M+1+s}=c_{M,j}d_{M,s}$ to expand \eqref{first series} as a quadratic in $s$:
    \begin{align*}
        (1+2(M+m+1)a_{j,m}+2a_{j,m}s)^2:=&\ \alpha^{(0)}_{M,m,j}+\alpha^{(1)}_{M,m,j}s+\alpha^{(2)}_{M,m,j}s^2\text{, where}\\
        \alpha^{(0)}_{M,m,j}=&\ \paren{1+2(M+m+1)a_{j,m}}^2,\\
        \alpha^{(1)}_{M,m,j}=&\ 4a_{j,m}\paren{1+2(M+m+1)a_{j,m}}\text{, and}\\
        \alpha^{(2)}_{M,m,j}=&\ 4a_{j,m}^2.
    \end{align*}
    Appealing to Tonelli's theorem, \eqref{first series} can thus be written
    \begin{align}\label{relabelled and simple}
        \sum_{j=1}^mc_{M,j}\paren{\alpha^{(0)}_{M,m,j}\sum_{s=1}^\infty d_{M,s}+\alpha^{(1)}_{M,m,j}\sum_{s=1}^\infty sd_{M,s}+\alpha^{(2)}_{M,m,j}\sum_{s=1}^\infty s^2d_{M,s}}. 
    \end{align}
    Again by Tonelli's theorem, writing the derivatives of the geometric series in $s$
    \begin{align*}
        \sum_{s=1}^\infty d_{M,s}&=(2M+1)\int_0^1\frac{x}{1-x}(1-x)^{2M}\,dx=\frac{1}{2M},\\
        \sum_{s=1}^\infty sd_{M,s}
        &=(2M+1)\int_0^1x(1-x)^{2M-2}\,dx=\frac{2M+1}{2M(2M-1)}\\
        \sum_{s=1}^\infty s^2d_{M,s}
        &=(2M+1)\left(\int_0^1x(1-x)^{2M-2}\,dx+2\int_0^1x^2(1-x)^{2M-3}\,dx\right)\\
        &=\frac{2M+1}{2M(2M-1)}+\frac{4(2M+1)}{(2M)(2M-1)(2M-2)}=\frac{(2M+2)(2M+1)}{2M(2M-1)(2M-2)}.
    \end{align*}
    For $M\geq5$, it is elementary to check that each of the preceding is no greater than $\frac{1}{M}$. We therefore can upper bound \eqref{relabelled and simple} by
    \begin{equation}\label{getting simpler}
        \frac{1}{M}\sum_{j=1}^m\frac{\paren{1+2(M+m+2)a_{j,m}}^2}{\binom{2M+2}{M+1-j}}.
    \end{equation}
    We show that each summand is decreasing in $M$. To that end, fix any particular $1\leq j\leq m$ and consider the ratios
    \begin{align*}
    \frac{\paren{1+2(M+m+3)a_{j,m}}^2}{\paren{1+2(M+m+2)a_{j,m}}^2}\leq\paren{\frac{M+m+3}{M+m+2}}^2&<3,\text{ and}\\
    \frac{\binom{2M+4}{M+2-j}}{\binom{2M+2}{M+1-j}}=\frac{(2M+4)(2M+3)}{(M+2-j)(M+2+j)}\geq\frac{(2M+4)(2M+3)}{(M+1)(M+3)}&\geq3
    \end{align*}
    for $m,M\geq 1$. Thus each summand is maximized at $M=m$ and we can bound \eqref{getting simpler} by
    \begin{equation}\label{no M dependence}
        \frac{1}{M}\sum_{j=1}^m\frac{\paren{1+2(M+m+2)a_{j,m}}^2}{\binom{2M+2}{M+1-j}}\leq\frac{1}{m}\sum_{j=1}^m\frac{(1+(4m+4)a_{j,m})^2}{\binom{2m+2}{m+1-j}}.
    \end{equation}
    By \cref{simple ajm}, when $j>\frac{m}{2}$ we have $a_{j,m}=\frac{1}{j}<\frac{2}{m}$. For such $j$,
    \begin{align*}
        \frac{(1+\frac{1}{j}(4m+4))^2}{\binom{2m+2}{m+1-j}}\leq\frac{(9+\frac{8}{m})^2}{2m+2}<\frac{50}{m+1}
    \end{align*}
    if $m\geq 8.$ There are at most $\frac{m}{2}$ many such $j$, so by the above estimate and utilizing the bound in \cref{simple ajm} for $a_{j,m}$ with $j\leq\lfloor m/2\rfloor$, we bound \eqref{no M dependence} by
    \begin{align}\frac{1}{m}\sum_{j=1}^m\frac{(1+(4m+4)a_{j,m})^2}{\binom{2m+2}{m+1-j}}&<\frac{m/2}{m}\frac{50}{m+2}+\sum_{j=1}^{\lfloor m/2\rfloor}\frac{1}{m}\frac{(1+(4m+4)a_{j,m})^2}{\binom{2m+2}{m+1-j}}\notag\\
    &<\frac{25}{m}+\sum_{j=1}^{\lfloor m/2\rfloor}\frac{1}{m}\frac{\paren{1+\frac{4m+4}{4\sqrt{3}}e^{\pi\sqrt{2m/3}}}^2}{\binom{2m+2}{m+1-j}}\notag\\
    &<\frac{25}{m}+\frac{(m+3)^2e^{2\pi\sqrt{2m/3}}}{3m}\sum_{j=1}^{\lfloor m/2\rfloor}\frac{1}{\binom{2m+2}{m+1-j}}\label{almost there}
    \end{align}
    The function $\binom{2m+2}{m+1-x}$ is maximized at $x=0$ and decreasing in $x$. Thus
    $$\binom{2m+2}{m+1-j}\geq\binom{2m+2}{\lfloor m/2\rfloor}\geq\paren{\frac{2m+2}{\lfloor m/2\rfloor}}^{\lfloor m/2\rfloor}\geq\paren{\frac{4m+4}{m}}^{\lfloor m/2\rfloor}\geq 4^{\lfloor m/2\rfloor}\geq2^{m-1},$$
    yielding $\displaystyle\sum_{j=1}^{\lfloor m/2\rfloor}\frac{1}{\binom{2m+2}{m+1-j}}\leq\frac{m}{2^m},$ bounding \eqref{almost there} by
    \begin{equation}\label{g(m)}
        g(m):=\frac{25}{m}+\frac{(m+3)^2e^{2\pi\sqrt{2m/3}}}{2^{m}\cdot3}.
    \end{equation}
    We first claim that $g$ is decreasing for $m\geq77.$ As $\frac{25}{m}$ is always decreasing, it suffices to consider the logarithmic derivative
    \begin{align*}
        \frac{d}{dm}\paren{2\ln(m+3)+2\pi\sqrt{2m/3}-m\ln2-\ln3}=\frac{2}{m+3}+\pi\sqrt{\frac{2}{3m}}-\ln2,
    \end{align*}
    which is negative for $m\geq77$. One then easily verifies that $g(77)<1$, and thus \eqref{final inequality to show} holds for all $N\geq154.$ For the finitely many remaining $5\leq N\leq153$, we verify \eqref{final inequality to show} by exhausting the remaining cases in $N$ and $M=\lfloor p/2\rfloor$ for $2m\leq p<2N-2$. For each combination of $N$ and $M$, we outright compute each term in the sum for each $k$ up to a large $k_{\lim}\in\mathbb{N}$ using Python's \verb|Fraction| module for an exact, errorless arithmetic sum, and bound the tail for large $k$ as in \eqref{relabelled and simple} but with each inner sum starting at $s={k_{\lim}-M}-1$ instead of $s=1$. We then obtain explicit, rigorous upper bounds for the expression on the left side of \eqref{final inequality to show} and verify that each satisfies the desired inequality. See \cref{Appendix A} for details.
\end{proof}
We conclude with the proof of \cref{Main Theorem B}, which follows easily from the work already done.

\textbf{Theorem 1.2.} \textit{Let $N\in\mathbb{N}$, and set $m=\lfloor N/2\rfloor$. For any even $p$ with $2\leq p\leq 2m-2$, there are uncountably many minima of the $p$-frame potential on $S^1$. For even $p\geq2m$, the unique minimizer is $X_N^{(h)}$.}
\begin{proof}
    When $2\leq p\leq 2m-2$ is even, \cref{chebyshev coefficients} shows that the projective $p$-frame potential coefficients satisfy $\widehat{f}_n(p)>0$ for $1\leq n\leq p/2$ and $\widehat{f}_n(p)=0$ otherwise. By \eqref{chebyshev decomposition}, the minimizing configurations are exactly the $N$-point $(p/2)$-designs. By \cref{unique N-gon}, there are uncountably many such $X$, so by \cref{RP1 to S1} there exist uncountably many configurations on $S^1$ that minimize the $p$-frame potentials. Even $p$ where $2m\leq p\leq 2N-4$ are handled by \cref{Main Theorem A}. Even $p\geq2N$ are handled by \cite{pf_d2}. If $p=2N-2$, then \cref{unique N-gon} together with the fact that $S_n(X_N)=0$ for all $n<N$ shows that $X_N^{(h)}$ is the unique $(p/2)$-design. 
\end{proof}

\section{Showing \eqref{final inequality to show} for $5\leq N\leq153$}\label{Appendix A}
We demonstrate the techniques that we implement in Python to show \eqref{final inequality to show} for the finitely many remaining $N$ and $M$ such that $M=\lfloor p/2\rfloor$ for $2m\leq p<2N-2$. We carry out these ideas in the file \verb|verification_5leqNleq153.py| which accompanies the arXiv version of this paper. The module \verb|Fraction| was used for exact arithmetic without floating point error. 
\subsection{Computing $a_{j,m}$}\label{appendix: recursion}
The definition of $a_{j,m}$ in \eqref{most general ajm} involves summing over the set $H_m$, which is inefficient to compute. We create a recurrence relation for $a_{j,m}$ which is less computationally expensive. First define
$$W(\alpha):=\prod_{k=1}^m\frac{1}{\alpha_k!k^{\alpha_k}},\quad\abs{\alpha}:=\sum_{k=1}^m\alpha_k,\quad\norm{\alpha}:=\sum_{k=1}^mk\alpha_k,\quad\text{and }\quad U_{j,r}(w):=\sum_{\substack{\alpha=(0,\ldots,0,\alpha_j,\ldots,\alpha_m)\\\abs{\alpha}=r,\ \norm{\alpha}\leq w}}W(\alpha).$$ 
It is clear that $U_{j,0}(w)=1$ for all $j$ as $\alpha=0$ is the only admissible multiindex. In addition, $U_{j,r}(w)=0$ if $rj>w$ as no multiindices are admissible. Finally,
\begin{equation}\label{recursive ajm}
a_{j,m}=\sum_{r=1}^{\lfloor m/j\rfloor}\big(U_{j,r}(m)-U_{j+1,r}(m)\big)\end{equation}
by comparing the admissible multiindices for each summand. Direct computation shows that for $e_k:=(0,\ldots,0,1,0,\ldots,0)$, the multiindex with $1$ in the $k$th component, so long as $\alpha_k\neq0$ then
$$\frac{1}{k\alpha_k}W(\alpha-e_k)=W(\alpha).$$
From this we see
$$rW(\alpha)=\sum_{k=1}^m\alpha_kW(\alpha)=\sum_{\substack{k=1\\\alpha_k\neq0}}^m\frac{1}{k}W(\alpha-e_k),$$
and summing over all admissible $\alpha$,
\begin{align*}rU_{j,r}(w)=\sum_{\substack{\alpha=(0,\ldots,0,\alpha_j,\ldots,\alpha_m)\\\abs{\alpha}=r,\ \norm{\alpha}\leq w}}\sum_{\substack{k=1\\\alpha_k\neq0}}^m\frac{1}{k}W(\alpha-e_k).\end{align*}
Noting that $\set{\alpha-e_k: \abs{\alpha}=r,\ \norm{\alpha}\leq w,\ \alpha_k\neq0}=\set{\alpha:\abs{\alpha}=r-1,\norm{\alpha}\leq w-k},$
\begin{align*}rU_{j,r}(w)=\sum_{k=j}^m\frac{1}{k}\sum_{\substack{\alpha=(0,\ldots,0,\alpha_j,\ldots,\alpha_m)\\\abs{\alpha}=r-1,\ \norm{\alpha}\leq w-k}}W(\alpha)=\sum_{k=j}^m\frac{1}{k}U_{j,r-1}(w-k).\end{align*}
Recalling that $U_{j,r-1}(w-k)=0$ if $j(r-1)>w-k$, we have
\begin{align*}
U_{j,r}(w)=\sum_{k=j}^{w-j(r-1)}\frac{1}{rk}U_{j,r-1}(w-k).
\end{align*}
As we know $U_{j+1,0}(m)=U_{j,0}(m)=1$, we can recover $U_{j,r}(m)$ and $U_{j+1,r}(m)$ for all $r$ using the sum above, and thus we can recover $a_{j,m}$ by \eqref{recursive ajm}.
\subsection{Splitting into Finite Sum and Remainder}
We fix a large $k_{\lim}\in\mathbb{N}$, and note first that $A_1\cup A_2$ is easily computable given any $k$ such that $k\geq M+2$: either $k-M$ is even or $k\mod N=0$ with $k-M$ being odd. We may therefore sum \eqref{final inequality to show} over $M+2\leq k<k_{\lim}$ such that $k\in A_1\cup A_2$ and then bound the tail sum for $k\geq k_{\lim}$. We remark that \eqref{relabelled and simple} is still a valid upper bound for the left side of \eqref{final inequality to show}, but the bounds on the inner sums now start at $s=s_{\min}:=k_{\lim}-M-1$. Duplicating the same arguments as before, we compute
\begin{align*}
	\sum_{s=s_{\min}}^\infty d_{M,s}&=\frac{2M+1}{(2M)\binom{2M+s_{\min}}{s_{\min}}}\\
    \sum_{s=s_{\min}}^\infty sd_{M,s}&=\frac{2M+1}{(2M)\binom{2M+s_{\min}}{s_{\min}}}\paren{s_{\min}+\frac{s_{\min}+1}{2M-1}}.\\
    \sum_{s=s_{\lim}}^\infty s^2d_{M,s}&=\frac{2M+1}{(2M)\binom{2M+s_{\min}}{s_{\min}}}\paren{s_{\min}^2+\frac{2s_{\min}(s_{\min}+1)}{2M-1}+\frac{(s_{\min}+1)(2s_{\min}+2M)}{(2M-1)(2M-2)}}.
\end{align*}
This together with the constants $\alpha^{(\ell)}_{M,m,j}$ and $c_{M,j}$ give us an upper bound on the infinite tail.

\subsection{Improving $w_{j,k}$}\label{true weights}
The above methodology works for every remaining $N$ and $M$ with a few exceptions occurring when $M-m$ is small. This primarily comes from the bound $\frac{|\widehat{f}_k(p)|}{\widehat{f}_j(p)}\leq w_{j,k}$ being suboptimal. For these few remaining cases, we first note that
$$\frac{d^2}{dp^2}\left[\ln\paren{\frac{|\widehat{f}_k(p)|}{\widehat{f}_j(p)}}\right]<0$$
for all $p\in(2M,2M+2),$ so a simple interval bisection method guarantees that we will find an interval $[p_-,p_+]$ which contains the $p_{\min}$ that maximizes the ratio. We then use \cref{chebyshev coefficients} to write
\begin{equation*}\frac{|\widehat{f}_k(p)|}{\widehat{f}_j(p)}=\paren{\prod_{\ell=j}^m\frac{p-2\ell}{p+2\ell+2}}\paren{\prod_{\ell=m+1}^{k-1}\frac{2\ell-p}{p+2\ell+2}}\leq\paren{\prod_{\ell=j}^m\frac{p_+-2\ell}{p_++2\ell+2}}\paren{\prod_{\ell=m+1}^{k-1}\frac{2\ell-p_-}{p_-+2\ell+2}}\end{equation*}
and proceed with the remaining computations with this weight in place of $w_{j,k}$. For $K>k$, writing
\begin{align*}
    \frac{|\widehat{f}_{K}(p)|}{\widehat{f}_j(p)}=\frac{|\widehat{f}_k(p)|}{\widehat{f}_j(p)}\cdot\frac{|\widehat{f}_{K}(p)|}{|\widehat{f}_k(p)|},
\end{align*}
we may reuse the numerically optimal bound for the first term and apply the naive bound in \cref{p ratio} to the second term, ensuring the computationally most expensive part need only be ran once for each combination of $N$ and $M$, not for every $K$. The only exception is for the case of $N=5$ and $M=2$: rather than upper bounding the ratio for all $p\in[4,6)$, we first subdivide the interval $[4,6]$ into many small subintervals and run the same optimization procedure described in this section to simultaneously handle all $p$ in each subinterval. We additionally recompute the optimal ratio for each index $k\leq20$ and only then switch to the naive bound in \cref{p ratio} for $21\leq k<200$. As the minimizing $p$ for the ratio changes with $k$ and $j$, restricting the range of $p$ has just enough of an effect to show \eqref{final inequality to show}.

\section*{AI Disclosure}
The free version of ChatGPT's GPT-6 model was used to test some of the author's ideas which are in the paper. It suggested the work of \cite{HONG1982255} around which many of the ideas are based, completed the process of simplifying some of the upper bounds throughout the paper (to include suggesting the bound in \cite{Banerjee2022New}), generated the recurrence relation in \cref{appendix: recursion} and bisection method in \cref{true weights}, wrote a small portion of the final code for the Python check, and was used to validate that the code worked as intended. At no point did AI write any part of this manuscript. The authors take full responsibility for the work and its correctness.

\bibliographystyle{plain}
\bibliography{refs}

\bigskip
\footnotesize

\textsc{Department of Mathematics, Tufts University, Medford MA 02131, USA}\\
\textit{E-mail address}: \texttt{daniel.riley@tufts.edu}

\end{document}